\documentclass{amsart}
\usepackage[top=25mm, bottom=25mm, left=25mm, right=25mm]{geometry}
\usepackage{graphicx}
\usepackage{amsmath}
\allowdisplaybreaks[4]
\usepackage{amssymb}
\usepackage{amsthm}
\usepackage{amsfonts}
\usepackage{bm}
\usepackage{mathtools}
\usepackage{empheq}
\usepackage{tikz}

\usepackage{enumitem}
\usepackage{booktabs}
\usepackage{dsfont}

\usepackage{longtable}
\usepackage{float}

\usepackage{mathrsfs}
\usepackage{stmaryrd}

\usepackage{url}

\theoremstyle{definition}

\newtheorem{definition}{Definition}[section]

\newtheorem{lemma}[definition]{Lemma}
\newtheorem{theorem}[definition]{Theorem}

\newtheorem{remark}[definition]{Remark}

\numberwithin{equation}{section}

\makeatletter
\def\subsection{\@startsection{subsection}{2}%
  \z@{-.8\linespacing\@plus.2\linespacing}%
  {.5\linespacing}%
  {\normalfont\normalsize\bfseries}}
\makeatother

\title[Infinitude of non-Wall-Sun-Sun primes]{Infinitude of non-Wall-Sun-Sun primes:\\At least $4.07\%$ of primes are non-Wall-Sun-Sun primes}
\author{Yuta Nishibuchi}
\date{}

\keywords{Wall-Sun-Sun primes, Fibonacci-Wieferich primes, Fibonacci numbers.}
\subjclass[2020]{Primary 11B39; Secondary 11A07, 11A41, 11N05.}
\address{Yuta Nishibuchi\\Mathematical Institute, Tohoku University\\6-3, Aoba, Aramaki, Aoba-ku, Sendai 980-8578, Japan}
\email{nishibuchi.yuta.s2@dc.tohoku.ac.jp, nishibuchi.yuta.formath@gmail.com}
\thanks{ORCID: 0009-0007-1058-3819}

\begin{document}

\begin{abstract}
    A prime $p$ is called a Wall-Sun-Sun prime (also called a Fibonacci-Wieferich prime) if $p^2$ divides $F_{p-\left(\frac{p}{5}\right)}$, where $F_n$ is the $n$-th Fibonacci number and $\left(\frac{p}{5}\right)$ is the Legendre symbol. We prove that the lower density of the set of non-Wall-Sun-Sun primes relative to the set of primes is greater than $0.0407$. The proof is a further development of a method for evaluating the determinant of a matrix, originally introduced by Matsusaka and reconstructed by Bachmann.
\end{abstract}

\maketitle

\tableofcontents

\section{Introduction}
Let $\{F_n\}_{n=0}^{\infty}$ be the sequence of Fibonacci numbers defined by the recurrence formula $F_0=0,F_1=1,F_{n+2}=F_{n}+F_{n+1}$. A prime $p$ is called a Wall-Sun-Sun prime (also called a Fibonacci-Wieferich prime) if $F_{p-\left(\frac{p}{5}\right)}\equiv0\mod{p^2}$, where $\left(\frac{p}{5}\right)$ is the Legendre symbol. It is known that $F_{p-\left(\frac{p}{5}\right)}\equiv0\mod{p}$ always holds. There are no Wall-Sun-Sun primes below $2\times 10^{14}$ (see \cite{McIntosh_and_Roettger}), but the infinitude of non-Wall-Sun-Sun primes has not been proven without the assumption of the abc-conjecture of Masser-Oesterlé-Szpiro for number fields (see \cite{Peng}).

Recently, H. Bachmann \cite{Bachmann}, building on a method originally introduced by T. Matsusaka \cite{Matsusaka}, showed that there are infinitely many non-Wolstenholme primes and non-Wieferich primes.

In this paper, by refining and extending this method with additional arguments, we not only prove the infinitude of non-Wall-Sun-Sun primes but also obtain a quantitative lower bound on the lower density relative to the set of primes.

Let $\pi(x)$ be the prime-counting function. Let $W^c$ be the set of non-Wall-Sun-Sun primes.

\begin{theorem}
\label{main_thm}
    We have 
    \[\liminf_{x\rightarrow\infty}\frac{|W^c\cap[0,x]|}{\pi(x)}>0.0407.\]
    In particular, there are infinitely many non-Wall-Sun-Sun primes.
\end{theorem}

We obtain this lower bound by appropriately choosing the parameters $(\theta,R,f)$ in the following Theorem~\ref{precisely_thm}, but we do not pursue the optimal choice of $(\theta,R,f)$ in the proof of Theorem~\ref{main_thm}. It is not expected that the lower bound will be significantly improved from $0.0407$ by changing the choice of $(\theta,R,f)$.
\begin{theorem}
\label{precisely_thm}
    Let $\theta\in[\frac{1}{2},1)$ be a rational number, $R>0$ a real number, and $f:[0,R]\rightarrow\mathbb{R}$ a continuous, piecewise $C^1$, and monotonically nondecreasing function.
    Then, we have
    \[\left(\liminf_{x\rightarrow\infty}\frac{|W^c\cap[0,x]|}{\pi(x)}\right)\int_0^Rf(x)dx+\int_0^Mg(x)dx\ge\frac{1}{2}\sum_{i=1}^{2}\int_0^R\min\{f(x),h_i(x)\}dx,\]
    where $M=\max\{5\theta,10(1-\theta)\}$,
    \begin{align*}
        g(x)=&2-\frac{1}{2}\max\left\{0,\min\left\{2\theta,\frac{2}{3}x,x-2(1-\theta),2x-2\theta\right\}\right\}-\frac{1}{2}\max\left\{0,\min\left\{2(1-\theta),\frac{1}{5}x,x-2\theta\right\}\right\}\\
        &-\frac{1}{2}\max\left\{0,\min\left\{2\theta,\frac{2}{5}x,x-2(1-\theta),2x-2\theta\right\}\right\}-\frac{1}{2}\max\left\{0,\min\left\{2(1-\theta),\frac{1}{3}x,x-2\theta\right\}\right\},\\
        h_1(x)&=\max\left\{0,2\min\left\{\frac{1}{3}x,\theta\right\}+2\min\left\{\frac{1}{10}x,1-\theta\right\}-\frac{1}{15}x-1\right\},\\
        h_2(x)&=\max\left\{0,2\min\left\{\frac{1}{5}x,\theta\right\}+2\min\left\{\frac{1}{6}x,1-\theta\right\}-\frac{2}{15}x-1\right\}.\\
    \end{align*}
\end{theorem}
The above two theorems will be proved throughout Sections 2 and 3.

\subsection{Idea of the proof}
We construct $Nn\times Nn$ matrices $K_n$ and $A_n$ for each positive integer $n$, where $N$ is a fixed positive integer determined afterward, and $A_n$ is the integer matrix obtained by clearing the denominators of the entries of $K_n$ by multiplying each $(a, b)$-entry by $L_a L_b$. We show that $\det K_n\ne0$, and so $\det A_n\ne0$.

If $p$ is a Wall-Sun-Sun prime, part of the entries of $K_n$ corresponds to a sum of products of values of an even function $E_{u,\ell}(x)$ and an odd function $O_{u,\ell}(x)$. This provides an upper bound for the rank of $A_n$ over the field $\mathbb{F}_p$, and it leads to $p^{Nn-r}\mid |\det A_n|$, where $r$ is the upper bound for the rank. Since $\det A_n\ne0$, a lower bound for $\limsup\frac{1}{(Nn)^2}\log|\det A_n|$ increases in proportion to the ratio of Wall-Sun-Sun primes. On the other hand, we have an upper bound for $\limsup\frac{1}{(Nn)^2}\log|\det A_n|$ by calculating the prime factorization of $L_a,L_b$. This leads to Theorem~\ref{precisely_thm}.

\subsection{Differences from Bachmann’s proof}
The proof is an extension of the method Bachmann used in \cite{Bachmann} to prove the infinitude of non-Wieferich primes. Our results were obtained through the following two changes.
\begin{enumerate}
    \item To obtain a quantitative bound, we prove $\det K_n\ne0$ without any assumptions on $n$.
    \item To obtain a nontrivial quantitative bound on the density of non-Wall-Sun-Sun primes, we refined the upper and lower bounds for $\frac{1}{(Nn)^2}\log|\det A_n|$.
\end{enumerate}

Regarding the second point, the following measures were mainly taken.
\begin{enumerate}[label=(\roman*)]
    \item (Construction of $K_n$) Bachmann uses an index set that consists of the same proportion of even and odd numbers. We introduce a parameter $\theta$, which is the proportion of odd numbers in the index set. 
    \item (Primes $p\equiv\pm2\mod{5}$) In Lemma~2 of Bachmann \cite{Bachmann} (which corresponds to Lemma~\ref{Matrix_rewrite_lem} in this paper), primes are classified modulo $3,4$ or $6$, and only cases where $p\equiv\pm1$ should be considered. In our situation, we have to classify primes modulo $3,5$ due to the characterization of Wall-Sun-Sun primes (see Lemma~\ref{characterize_lem}). We relate entries of $K_n$ modulo $p$ to a sum of $E_{u,\ell}(m)O_{u,\ell}(m)$ over a different interval in the case of $p\equiv\pm2\mod{5}$.
    \item (Optimization of $L_a,L_b$) The choice of $L_a,L_b$ directly affects the upper bound. We choose $L_a,L_b$ to be as small as possible among the integers clearing all denominators of the entries of $K_n$, up to primes that are negligible in the limit.
\end{enumerate}

\section{Preparation for the proof of the theorems}
We use the following characterization for Wall-Sun-Sun primes.
\begin{lemma}
\label{characterize_lem}
    For a prime $p\ge7$, $p$ is a Wall-Sun-Sun prime if and only if 
    \[\sum_{\substack{\frac{1}{5}p< k<\frac{1}{3} p\\k\in\mathbb{Z}}}\frac{(-1)^k}{k}\equiv\sum_{\substack{\frac{1}{3}p< k<\frac{3}{5} p\\k\in\mathbb{Z}}}\frac{(-1)^k}{k}\equiv0\mod{p}.\]
\end{lemma}
\begin{proof}
    Let $q_p=F_{p-\left(\frac{p}{5}\right)}/p$ be the Fibonacci quotient.

    See \cite[Theorem~3.2(5)]{Sun1} (in Chinese) or \cite[Theorem~4.1(5)]{Sun2} (in English) for 
    \[q_p\equiv\frac{2}{5}\sum_{\substack{\frac{1}{5}p< k<\frac{1}{3} p\\k\in\mathbb{Z}}}\frac{(-1)^k}{k}\mod{p}.\]
    
    Since $\frac{4}{5}p,\frac{2}{3}p$ are not integers, we have
    \begin{equation}
    \label{eq_0}
        \sum_{\substack{\frac{2}{3}p< k<\frac{4}{5} p\\k\in\mathbb{Z}}}\frac{(-1)^k}{k}\equiv-\sum_{\substack{\frac{2}{3}p< k<\frac{4}{5} p\\k\in\mathbb{Z}}}\frac{(-1)^{-k}}{-k}\equiv\sum_{\substack{\frac{2}{3}p< k<\frac{4}{5} p\\k\in\mathbb{Z}}}\frac{(-1)^{p-k}}{p-k}\equiv\sum_{\substack{\frac{1}{5}p< k<\frac{1}{3} p\\k\in\mathbb{Z}}}\frac{(-1)^k}{k}\equiv\frac{5}{2}q_p\mod{p}.
    \end{equation}
    By \cite[Theorem 3.2(3), (4), in Chinese]{Sun1} ((4) is established earlier in \cite[Theorem 2]{Williams}; see also \cite[Theorem 4.1(3), (4)]{Sun2} for an English account of these results), we also have
    \[q_p\equiv-\frac{2}{5}\sum_{\substack{1\le k<\frac{2}{5} p\\k\in\mathbb{Z}}}\frac{(-1)^k}{k}\equiv\frac{2}{5}\sum_{\substack{1\le k<\frac{4}{5} p\\k\in\mathbb{Z}}}\frac{(-1)^k}{k}\mod{p}.\]
    Since $\frac{2}{5}p,\frac{2}{3}p$ are not integers, we have
    \[\sum_{\substack{\frac{1}{3}p< k<\frac{3}{5} p\\k\in\mathbb{Z}}}\frac{(-1)^k}{k}\equiv\sum_{\substack{\frac{2}{5}p< k<\frac{2}{3} p\\k\in\mathbb{Z}}}\frac{(-1)^k}{k}=\sum_{\substack{1\le k<\frac{4}{5} p\\k\in\mathbb{Z}}}\frac{(-1)^k}{k}-\sum_{\substack{1\le k<\frac{2}{5} p\\k\in\mathbb{Z}}}\frac{(-1)^k}{k}-\sum_{\substack{\frac{2}{3}p< k<\frac{4}{5} p\\k\in\mathbb{Z}}}\frac{(-1)^k}{k}\equiv\frac{5}{2}q_p\mod{p},\]
    where the first equivalence is obtained by an argument similar to that in \eqref{eq_0}. Thus, 
    \[q_p\equiv0\mod{p}\quad\Leftrightarrow\quad\sum_{\substack{\frac{1}{5}p< k<\frac{1}{3} p\\k\in\mathbb{Z}}}\frac{(-1)^k}{k}\equiv\sum_{\substack{\frac{1}{3}p< k<\frac{3}{5} p\\k\in\mathbb{Z}}}\frac{(-1)^k}{k}\equiv0\mod{p}.\]
\end{proof}
Let $\alpha=\frac{1}{5},\beta=\frac{1}{3},\gamma=\frac{3}{5}$.

From now on, let $n$ be a positive integer. 

We construct a matrix $K_n$. Let $\theta\in[\frac{1}{2},1)$ be a fixed rational number, which is the proportion of odd numbers in the index set $I$ of $K_n$. Let $N$ be a fixed positive integer such that $\theta N, (1-\theta)N\in\mathbb{Z}$. We define the index set $I$ of $K_n$ by \[I=\{2v-1\mid v\in\mathbb{Z},1\le v\le\theta Nn\}\cup\{2v\mid v\in\mathbb{Z},1\le v\le(1-\theta)Nn\}.\]

The matrix $K_n$ is an $Nn\times Nn$ matrix with index set $I^2$. For each $u\in I$, $\ell\in\{1,2\}$, and $\eta\in\{\alpha,\beta\}$, let 
\begin{align*}
    S(u,\ell,\eta)=\sum_{j\in J_{u,\eta}}\frac{1}{|j-\eta|^\ell},\quad\text{where}\quad J_{u,\eta}=\{j\in\mathbb{Z}~|~|j-\eta|<u,~j\equiv u\pmod2\}.
\end{align*}
Set the $(a,b)$-entry ($a,b\in I$) of $K_n$ by
\begin{equation}
\label{K_n_def_equ}
    (K_n)_{(a,b)}=\begin{cases}
    \displaystyle\frac{2a}{b^2-a^2}(S(a,1,\beta)-S(a,1,\alpha)-S(b,1,\beta)+S(b,1,\alpha)) & \text{if }a\ne b, \\
    S(a,2,\beta)-S(a,2,\alpha) & \text{if }a=b.
\end{cases}\end{equation}

\begin{lemma}
\label{detK_n_nonzero_lem}
    For all $n$, $\det K_n\ne0$
\end{lemma}
\begin{proof}
    Let $S$ be a symmetric matrix with index $I^2$ defined by $S_{(a,b)}=\frac{1}{a}(K_n)_{(a,b)}$ for each $a,b\in I$. Then, $\det K_n=(\prod_{a\in I}a)\det S$.
    Let $I_o=I\cap(2\mathbb{Z}+1),I_e=I\cap2\mathbb{Z}$, and let $S_o,S_e$ be the submatrix of $S$ obtained by restricting the indices to $I_o^2,I_e^2$, respectively. Let $Y$ be the $|I_o|\times|I_e|$ submatrix of $S$ obtained by restricting the row indices to $I_o$ and the column indices to $I_e$. Then, we have $|\det S|=|\det S_o||\det(S_e-Y^tS_o^{-1}Y)|$.

    If $S_o$ is positive definite and $S_e$ is negative definite, then $S_e-Y^tS_o^{-1}Y$ is also negative definite, and $\det S_o\ne0, \det(S_e-Y^tS_o^{-1}Y)\ne0$. Thus, it suffices to show that $S_o$ is positive definite and $S_e$ is negative definite. By the Gershgorin circle theorem, it suffices to show
    \begin{enumerate}
        \item $\displaystyle\sum_{b\in I_o,b\ne a}|S_{(a,b)}|<S_{(a,a)}$ for all $a\in I_o$,
        \item $\displaystyle\sum_{b\in I_e,b\ne a}|S_{(a,b)}|<-S_{(a,a)}$ for all $a\in I_e$.
    \end{enumerate}

    For each $u\in I$ and $\ell\in\{1,2\}$, let $S(u,\ell)=S(u,\ell,\beta)-S(u,\ell,\alpha)$. Since $J_{u+2,\eta}\setminus J_{u,\eta}=\{-u,u+2\}$ for $\eta\in\{\alpha,\beta\}$,
    \begin{align*}
        &S(u,1)-S(u+2,1)=-\left(\frac{1}{|-u-\frac{1}{3}|}+\frac{1}{|u+2-\frac{1}{3}|}\right)+\left(\frac{1}{|-u-\frac{1}{5}|}+\frac{1}{|u+2-\frac{1}{5}|}\right)\\
        =&\frac{2(u+1)}{(u+1)^2-\frac{16}{25}}-\frac{2(u+1)}{(u+1)^2-\frac{4}{9}}=\frac{88}{225}\frac{u+1}{\left((u+1)^2-\frac{4}{9}\right)\left((u+1)^2-\frac{16}{25}\right)}\\
        <&\frac{88}{225}\frac{u+1}{((u+1)^2-1)^2}=\frac{22}{225}\left(\frac{1}{u^2}-\frac{1}{(u+2)^2}\right).
    \end{align*}
    Thus, for all $a,b\in I$ such that $a<b$ and $a\equiv b\mod{2}$, we have
    \[0<S(a,1)-S(b,1)<\frac{22}{225}\left(\frac{1}{a^2}-\frac{1}{b^2}\right),\quad\text{and}\quad 0<S_{(a,b)}=\frac{2(S(a,1)-S(b,1))}{b^2-a^2}<\frac{44}{225a^2b^2}.\]
    Because $S$ is symmetric, $0<S_{(a,b)}<44/(225a^2b^2)$ also holds for pairs $b<a$.

    For $\ell=2$, we have
    \begin{align*}
        &S(u,2)-S(u+2,2)=-\left(\frac{1}{|-u-\frac{1}{3}|^2}+\frac{1}{|u+2-\frac{1}{3}|^2}\right)+\left(\frac{1}{|-u-\frac{1}{5}|^2}+\frac{1}{|u+2-\frac{1}{5}|^2}\right)\\
        =&\frac{2\left((u+1)^2+\frac{16}{25}\right)}{\left((u+1)^2-\frac{16}{25}\right)^2}-\frac{2\left((u+1)^2+\frac{4}{9}\right)}{\left((u+1)^2-\frac{4}{9}\right)^2}>0
    \end{align*}
    since $\frac{2((u+1)^2+x^2)}{((u+1)^2-x^2)^2}$ is monotonically increasing on $x\in[0,u+1)$. Hence, we have $S(u+2,\ell)<S(u,\ell)$. Moreover,
    \begin{align*}
        &\frac{(u+1)^2+\frac{16}{25}}{\left((u+1)^2-\frac{16}{25}\right)^2}-\frac{(u+1)^2+\frac{4}{9}}{\left((u+1)^2-\frac{4}{9}\right)^2}<\frac{1}{(u+1)^2-\frac{16}{25}}+\frac{32}{25}\frac{1}{\left((u+1)^2-\frac{16}{25}\right)^2}-\frac{1}{(u+1)^2-\frac{4}{9}}\\
        <&\frac{44}{225}\frac{1}{((u+1)^2-1)^2}+\frac{32}{25}\frac{1}{((u+1)^2-1)^2}=\frac{332}{225}\frac{1}{((u+1)^2-1)^2}<\frac{83}{225}\left(\frac{1}{u^2}-\frac{1}{(u+2)^2}\right).
    \end{align*}
    For $a\in I_e$, we have $S(a,2)\le S(2,2)=(9+\frac{9}{25})-(25+\frac{25}{81})<-15$. For $a\in I_o$, we have
    \[S(1,2)=\frac{11}{16}>\frac{44}{135},\quad S(a,2)>S(3,2)-\frac{166}{225}\left(\frac{1}{9}-\frac{1}{a^2}\right)>S(3,2)-\frac{1}{9}=\frac{12913}{28224}>\frac{44}{135}\quad(\text{if }a\ge3).\]

    Therefore, we have (1) because for all $a\in I_o$,
    \[\sum_{b\in I_o,b\ne a}|S_{(a,b)}|<\frac{44}{225a^2}\sum_{b\in\mathbb{Z},b\ge1}\frac{1}{b^2}\le\frac{22\pi^2}{675a}<\frac{220}{675a}=\frac{44}{135a}<\frac{S(a,2)}{a}=S_{(a,a)}.\quad(a\ge1)\]
    Similarly, we have (2) since $-S(a,2)/a>15/a$ if $a$ is even.
\end{proof}

The next step of the proof is to express the entries of a submatrix of $K_n$ as a sum of products of values of even and odd functions over the field $\mathbb{F}_p$ for each Wall-Sun-Sun prime $p$ (Lemma~\ref{Matrix_rewrite_lem}). We prepare notation to state Lemma~\ref{Matrix_rewrite_lem}. For each $u\in I$ and $\ell\in\{1,2\}$, define an even function $E_{u,\ell}(x)$ and an odd function $O_{u,\ell}(x)$ as follows:
\[E_{u,\ell}(x)=\frac{1}{(x+u)^\ell}+\frac{(-1)^\ell}{(x-u)^\ell},\quad O_{u,\ell}(x)=\frac{1}{(x+u)^\ell}-\frac{(-1)^\ell}{(x-u)^\ell}.\]
Then, we have
\begin{equation}
\label{EO_equ}
    E_{a,1}(x)O_{b,1}(x)=\begin{cases}
    \displaystyle\frac{2a}{b^2-a^2}(O_{a,1}(x)-O_{b,1}(x)) & \text{if }a\ne b, \\
    O_{a,2}(x) & \text{if }a=b.
\end{cases}\end{equation}
For each prime $p$, set \[\alpha_p=\begin{cases}
\alpha=\frac{1}{5} & \text{if }p\equiv\pm1\mod{5}, \\
\beta=\frac{1}{3} & \text{if }p\equiv\pm2\mod{5},
\end{cases}\quad\beta_p=\begin{cases}
\beta=\frac{1}{3} & \text{if }p\equiv\pm1\mod{5}, \\
\gamma=\frac{3}{5} & \text{if }p\equiv\pm2\mod{5},
\end{cases}\quad T_p=2\mathbb{Z}\cap(\alpha_p p,\beta_p p),\] 
and
\begin{align*}
    I_p=\left\{u\in I~\middle|~u<\begin{cases}
        \frac{2}{3}p & \text{if }u:\text{odd}, \\
        \frac{1}{5}p & \text{if }u:\text{even}.
\end{cases}\right\}\quad(\text{if }p\equiv\pm1\mod{5}),\\
I_p=\left\{u\in I~\middle|~u<\begin{cases}
        \frac{2}{5}p & \text{if }u:\text{odd}, \\
        \frac{1}{3}p & \text{if }u:\text{even}.
\end{cases}\right\}\quad(\text{if }p\equiv\pm2\mod{5}).
\end{align*}
\begin{lemma}
\label{p-adic_unit_lem}
    Let $p\ge7$ be a prime.
    \begin{enumerate}
        \item For all $u\in I_p$, $\eta\in\{\alpha,\beta\}$, and $j\in J_{u,\eta}$, $|j-\eta|$ is a $p$-adic unit.
        \item For all $a,b\in I_p$ such that $a\ne b$, $a\pm b$ are $p$-adic units.
        \item For all $u\in I_p$ and $m\in T_p$, $m\pm u$ are $p$-adic units.
    \end{enumerate}
    In particular, if $p>MNn=\max\{5\theta,10(1-\theta)\}Nn$, all entries of $K_n$ are $p$-adic integers.
\end{lemma}
\begin{proof}
    (1) Since $p\ge7$, it suffices to show that if $u\in I_p$, $p\nmid|5j-1|$ and $p\nmid|3j-1|$ for all $j\in J_{u,\alpha}=\{-u+2,-u+4,\cdots,u\}=J_{u,\beta}$.
    
    If there exists $j\in J_{u,\alpha}$ such that $p\mid|5j-1|$, we can write $5j-1=\pm sp$ for some $s>0$. This $s$ should satisfy $sp\equiv\pm1\mod{5}$ and $s\equiv j+1\equiv u+1\mod{2}$ since $p$ is odd. Therefore, the least possible $s$ (denoted by $s_0$) is determined as
    \[s_0=\begin{cases}
        1 & \text{if }u:\text{even and }p\equiv\pm1\mod{5},\\
        2 & \text{if }u:\text{odd and }p\equiv\pm2\mod{5},\\
        3 & \text{if }u:\text{even and }p\equiv\pm2\mod{5},\\
        4 & \text{if }u:\text{odd and }p\equiv\pm1\mod{5}.
    \end{cases}\]
    Since $\frac{1}{5}s_0p\le |j-\alpha|<u$, this means that if there exists $j\in J_{u,\alpha}$ such that $p\mid|5j-1|$, 
    \[ u>\begin{cases}
        \frac{1}{5}p & \text{if }u:\text{even and }p\equiv\pm1\mod{5},\\
        \frac{2}{5}p & \text{if }u:\text{odd and }p\equiv\pm2\mod{5},\\
        \frac{3}{5}p & \text{if }u:\text{even and }p\equiv\pm2\mod{5},\\
        \frac{4}{5}p & \text{if }u:\text{odd and }p\equiv\pm1\mod{5}.
    \end{cases}\]
    Similarly, if there exists $j\in J_{u,\beta}$ such that $p\mid|3j-1|$,
    \[u>\begin{cases}
        \frac{1}{3}p & \text{if }u:\text{even},\\
        \frac{2}{3}p & \text{if }u:\text{odd}.
    \end{cases}\]
    Since $\frac{1}{5}p,\frac{1}{3}p,\frac{2}{5}p,\frac{2}{3}p$ are not integers, we obtain the conclusion by taking the contrapositive.

    (2) If both $a,b$ are odd, $a\pm b$ is even, but $|a\pm b|<\frac{4}{3}p<2p$. Thus, $a\pm b$ are not multiples of $p$. If at least one of $a,b$ is even, we have $|a\pm b|<p$, and $a\pm b$ are not multiples of $p$. Since $a\ne b$, $a\pm b$ are $p$-adic units.

    (3) If $u$ is even, 
    \[0<m-u<m+u<\begin{cases}
        \frac{1}{3}p+\frac{1}{5}p=\frac{8}{15}p & (\text{if }p\equiv\pm1\mod{5}),\\
        \frac{3}{5}p+\frac{1}{3}p=\frac{14}{15}p & (\text{if }p\equiv\pm2\mod{5}).
    \end{cases}\]
    If $u$ is odd, then $u\pm m\ne0$ since $m$ is even, and 
    \[|m\pm u|\le m+u<\begin{cases}
        \frac{1}{3}p+\frac{2}{3}p=p & (\text{if }p\equiv\pm1\mod{5}),\\
        \frac{3}{5}p+\frac{2}{5}p=p & (\text{if }p\equiv\pm2\mod{5}).
    \end{cases}\]
    In any case, $m\pm u$ are $p$-adic units.

    Lastly, suppose $p>MNn=\max\{5\theta,10(1-\theta)\}Nn$. Then, we have $I_p=I$. Moreover, $p\ge7$ since $M\ge\frac{10}{3}$ and $N\ge2$. Hence, all denominators of the entries of $K_n$ are $p$-adic units by (1) and (2). Thus, all entries of $K_n$ are $p$-adic integers.
\end{proof}

\begin{lemma}
\label{Matrix_rewrite_lem}
    Suppose $p\ge7$ is a Wall-Sun-Sun prime.
    \begin{enumerate}
        \item If $p\equiv\pm1\mod{5}$, for all $a,b\in I_p$, 
        \[(K_n)_{(a,b)}\equiv\sum_{m\in T_p}E_{a,1}(m)O_{b,1}(m)\mod{p},\]
        \item If $p\equiv\pm2\mod{5}$, for all $a,b\in I_p$, 
        \[(K_n)_{(a,b)}\equiv-\sum_{m\in T_p}E_{a,1}(m)O_{b,1}(m)\mod{p}.\]
    \end{enumerate}
\end{lemma}
\begin{proof}
    By Lemma~\ref{p-adic_unit_lem}, all rationals appearing in the equations are $p$-adic integers.
    
    First, for $u\in I_p$, $m\in T_p$, and $\ell\in\{1,2\}$, we have
    \begin{align*}
        &\sum_{m\in T_p}O_{u,\ell}(m)=\sum_{m\in T_p}\frac{1}{(m+u)^\ell}-(-1)^\ell\sum_{m\in T_p}\frac{1}{(m-u)^\ell}\\
        =&\sum_{\substack{\alpha_pp<k<\beta_pp\\k\equiv u\pmod{2}}}\frac{1}{k^\ell}-(-1)^\ell\sum_{\substack{\alpha_pp<k<\beta_pp\\k\equiv u\pmod{2}}}\frac{1}{k^\ell}\\
        &+\sum_{\substack{\beta_pp<k<\beta_pp+u\\k\equiv u\pmod{2}}}\frac{1}{k^\ell}-\sum_{\substack{\alpha_pp<k<\alpha_pp+u\\k\equiv u\pmod{2}}}\frac{1}{k^\ell}-(-1)^\ell\sum_{\substack{\alpha_pp-u<k<\alpha_pp\\k\equiv u\pmod{2}}}\frac{1}{k^\ell}+(-1)^\ell\sum_{\substack{\beta_pp-u<k<\beta_pp\\k\equiv u\pmod{2}}}\frac{1}{k^\ell}.
    \end{align*}
    
    Regarding the first two sums, we take the difference at $u=a$ and $u=b$, and we have
    \[\left(\sum_{\substack{\alpha_pp<k<\beta_pp\\k\equiv a\pmod{2}}}\frac{1}{k^\ell}-(-1)^\ell\sum_{\substack{\alpha_pp<k<\beta_pp\\k\equiv a\pmod{2}}}\frac{1}{k^\ell}\right)-\left(\sum_{\substack{\alpha_pp<k<\beta_pp\\k\equiv b\pmod{2}}}\frac{1}{k^\ell}-(-1)^\ell\sum_{\substack{\alpha_pp<k<\beta_pp\\k\equiv b\pmod{2}}}\frac{1}{k^\ell}\right)\equiv0\mod{p}\]
    because if $\ell=2$ or $a\equiv b\mod{2}$, the left-hand side is zero, and if $\ell=1$ and $a\not\equiv b\mod{2}$, the congruence holds by Lemma~\ref{characterize_lem}.

    We rewrite the remaining four sums. We have
    \begin{align}
        &\sum_{\substack{\beta_pp<k<\beta_pp+u\\k\equiv u\pmod{2}}}\frac{1}{k^\ell}-\sum_{\substack{\alpha_pp<k<\alpha_pp+u\\k\equiv u\pmod{2}}}\frac{1}{k^\ell}-(-1)^\ell\sum_{\substack{\alpha_pp-u<k<\alpha_pp\\k\equiv u\pmod{2}}}\frac{1}{k^\ell}+(-1)^\ell\sum_{\substack{\beta_pp-u<k<\beta_pp\\k\equiv u\pmod{2}}}\frac{1}{k^\ell}\\
        =&\sum_{\substack{\beta_pp-u<k<\beta_pp+u\\k\equiv u\pmod{2}}}\left(k\frac{k-\beta_pp}{|k-\beta_pp|}\right)^{-\ell}-\sum_{\substack{\alpha_pp-u<k<\alpha_pp+u\\k\equiv u\pmod{2}}}\left(k\frac{k-\alpha_pp}{|k-\alpha_pp|}\right)^{-\ell}\label{1/k_sum_equ}
    \end{align}
    
    (1) In the case of $p\equiv\pm1\mod{5}$, $\alpha_p=\alpha=\frac{1}{5}$, and $\beta_p=\beta=\frac{1}{3}$. Let $p=5Q+\varepsilon=3Q'+\varepsilon'$ ($\varepsilon,\varepsilon'\in\{\pm1\}$).
    Consider the change of variables 
    \[k=\begin{cases}
        Q+\varepsilon j & (\text{for } \alpha p-u<k<\alpha p+u),\\
        Q'+\varepsilon' j & (\text{for } \beta p-u<k<\beta p+u).
    \end{cases}\]
    Then, 
    \[\begin{cases}
        k\frac{k-\alpha p}{|k-\alpha p|}\equiv|k-\alpha p|=|\varepsilon(j-\alpha)|=|j-\alpha| & (\text{for } \alpha p-u<k<\alpha p+u),\\
        k\frac{k-\beta p}{|k-\beta p|}\equiv|k-\beta p|=|\varepsilon'(j-\beta)|=|j-\beta| & (\text{for } \beta p-u<k<\beta p+u),
    \end{cases}\mod{p}.\]
    We also have 
    \[\begin{cases}
        k-\varepsilon j=\alpha(p-\varepsilon)\equiv0 & (\text{for } \alpha p-u<k<\alpha p+u),\\
        k-\varepsilon' j=\beta(p-\varepsilon')\equiv0 & (\text{for } \beta p-u<k<\beta p+u),
    \end{cases}\mod{2}.\]
    That is, $j\equiv k\equiv u\mod{2}$ in any case. Therefore, we can rewrite the sum \eqref{1/k_sum_equ} as $S(u,\ell,\beta)-S(u,\ell,\alpha)$. Since $a\pm b$ are $p$-adic units for all $a,b\in I_p$ by Lemma~\ref{p-adic_unit_lem}, comparing \eqref{K_n_def_equ} and \eqref{EO_equ}, we have
    \[(K_n)_{(a,b)}\equiv\sum_{m\in T_p}E_{a,1}(m)O_{b,1}(m)\mod{p}.\]

    (2) In the case of $p\equiv\pm2\mod{5}$, $\alpha_p=\beta=\frac{1}{3}$, and $\beta_p=\gamma=\frac{3}{5}$. Let $p=3Q'+\varepsilon'=5Q''+2\varepsilon''$ ($\varepsilon',\varepsilon''\in\{\pm1\}$). In this case, consider the change of variables 
    \[k=\begin{cases}
        Q'+\varepsilon' j & (\text{for } \beta p-u<k<\beta p+u),\\
        3Q''+\varepsilon'' (j+1) & (\text{for } \gamma p-u<k<\gamma p+u).
    \end{cases}\]
    Then, for $\gamma p-u<k<\gamma p+u$, we have $k-\gamma p=\varepsilon''(j-\alpha)$, and $k-\varepsilon'' j=\frac{1}{5}(3p-\varepsilon'')\equiv0\mod{2}$. Thus, 
    \[\sum_{\substack{\gamma p-u<k<\gamma p+u\\k\equiv u\pmod{2}}}\left(k\frac{k-\gamma p}{|k-\gamma p|}\right)^{-\ell}\equiv S(u,\ell,\alpha)\mod{p}.\]
    Again because $a\pm b$ are $p$-adic units, we obtain the conclusion by \eqref{K_n_def_equ} and \eqref{EO_equ}.
\end{proof}

\section{Integer matrix and proof of the theorems}
The last step of the proof is to construct the matrix $A_n$ and evaluate $\frac{1}{(Nn)^2}\log|\det A_n|$. We construct a matrix $A_n$ with integer entries by multiplying each row of the matrix $K_n$ by $L_a$ and each column by $L_b$ ($L_u$ is defined later and also depends on $Nn$). To make the upper bound for $\frac{1}{(Nn)^2}\log|\det A_n|$ as small as possible, we construct $L_u$ in a way that clears the prime factors in the denominators of the entries of $K_n$ as efficiently as possible.

By Lemma~\ref{p-adic_unit_lem}, all prime factors $p$ appearing in the denominator of an entry of $K_n$ satisfy $p\le MNn$.

For each prime $2\le p\le MNn$, we define $w_u(p)$ below and define $L_u$ as
\[L_u=\prod_{2\le p<MNn}p^{w_u(p)}\]
for each $u\in I$. For a prime $2\le p\le \sqrt{MNn}$, set
\[w_u(p)=v_p(2L),\]
where $v_p$ is the $p$-adic valuation and $L=\operatorname{lcm}\{1,2,\cdots,MNn\}$ is the least common multiple of $1,2,\cdots,MNn$. For a prime $\sqrt{MNn}<p\le MNn$, let 
\[w'_u(p)=\begin{cases}
    1 & \text{if }v_p(j-\eta)\ge1\text{ for some }\eta\in\{\alpha,\beta\}\text{ and }j\in J_{u,\eta},\\
    0 & \text{otherwise}.
\end{cases}\]
and set
\[w_u(p)=\begin{cases}
    1 & \text{if }u:\text{odd and }p\le\max\{u+2(1-\theta)Nn,\frac{u}{2}+\theta Nn\}, \\
    w'_u(p) & \text{if }u:\text{odd and }p>\max\{u+2(1-\theta)Nn,\frac{u}{2}+\theta Nn\},\\
    1 & \text{if }u:\text{even and }p\le u+2\theta Nn, \\
    w'_u(p) & \text{if }u:\text{even and }p>u+2\theta Nn.
\end{cases}\]

\begin{lemma}
\label{upper_bound_lem}
    All of the entries of the matrix $A_n$ are integers. Moreover,
    \[\limsup_{n\rightarrow\infty}\frac{1}{(Nn)^2}\log|\det A_n|\le\int_0^Mg(x)dx,\]
    where $g:[0,M]\rightarrow\mathbb{R}$ is the continuous function defined in the statement of Theorem~\ref{precisely_thm}.
\end{lemma}
\begin{proof}
    First, we prove that $A_n$ has integer entries. Let $(a,b)\in I^2$. Since 
    \[(A_n)_{(a,b)}=L_aL_b(K_n)_{(a,b)},\]
    it is sufficient to show that $L_aL_b(K_n)_{(a,b)}$ is a $p$-adic integer, or equivalently $v_p((K_n)_{(a,b)})+w_a(p)+w_b(p)\ge0$, for all primes $2\le p\le MNn$.
    
    Let $p$ be a prime less than or equal to $\sqrt{MNn}$. We have $|a\pm b|\le MNn$. We also have $|5j-1|,|3j-1|\le MNn$ for even $u\in\{a,b\}$ and $j\in J_{u,\alpha}= J_{u,\beta}$. If $u\in\{a,b\}$ is odd and $j\in J_{u,\alpha}=J_{u,\beta}$, $|5j-1|,|3j-1|$ are multiples of $2$ and $|5j-1|/2,|3j-1|/2\le MNn$.
    Therefore, 
    \[2L\cdot\frac{2a}{b^2-a^2}=2L\left(\frac{1}{b-a}-\frac{1}{a+b}\right)~(\text{when }a\ne b),~(2L)^\ell S(u,\ell,\eta)~(u\in\{a,b\},~\ell\in\{1,2\},~\eta\in\{\alpha,\beta\})\]
    are all $p$-adic integers by the definition of $L$. Thus, $L_aL_b(K_n)_{(a,b)}$ is a $p$-adic integer.
    
    Consider a prime $\sqrt{MNn}<p\le MNn$. Then, we have $p^2>MNn$. Let $u\in\{a,b\}$, $\ell\in\{1,2\}$, and $j\in J_{u,\alpha}$. If $u$ is odd, $|5j-1|$ is even, and we have $|5j-1|<5u\le2MNn<2p^2$. Thus, $p^2\nmid|5j-1|$. If $u$ is even, we have $|5j-1|<5u\le MNn<p^2$, and hence $p^2\nmid|5j-1|$. Therefore, we have $v_p(S(u,\ell,\alpha))\ge-\ell w'_u(p)$. Similarly, we have $v_p(S(u,\ell,\beta))\ge-\ell w'_u(p)$. When $a\ne b$, since $|a\pm b|\le 4\theta Nn<p^2$, we have $v_p(\frac{2a}{b^2-a^2})\ge-1$, and the equality holds if and only if $a\equiv\pm b\pmod{p}$. In the case of $a\pm b\equiv0\pmod{p}$ and $a\ne b$, we always have $w_a(p)=w_b(p)=1$. Indeed,
    \[\begin{cases}
        a:\text{odd},b:\text{odd}\Rightarrow 2p\le|a\pm b|\le a+b\Rightarrow p\le\frac{a}{2}+\theta Nn,p\le\frac{b}{2}+\theta Nn,\\
        a:\text{odd},b:\text{even}\Rightarrow p\le|a\pm b|\le a+b\Rightarrow p\le a+2(1-\theta)Nn,p\le b+2\theta Nn,\\
        a:\text{even},b:\text{odd}\Rightarrow p\le|a\pm b|\le a+b\Rightarrow p\le a+2\theta Nn,p\le b+2(1-\theta)Nn,\\
        a:\text{even},b:\text{even}\Rightarrow 2p\le|a\pm b|\le a+b\Rightarrow p\le a+2\theta Nn,p\le b+2\theta Nn\quad(\theta\ge\frac{1}{2}).
    \end{cases}\]
    By the above, we also have $v_p((K_n)_{(a,b)})+w_a(p)+w_b(p)\ge0$ for primes $\sqrt{MNn}<p\le MNn$.
    
    Next, we evaluate $\log|\det A_n|$. Since 
    \[\sup_{\substack{a,b\in I\\a\ne b}}\left\{\left|\frac{2a}{b^2-a^2}\right|\right\},\quad\sup_{\substack{j\in\mathbb{Z}\\\ell=1,2}}\left\{\frac{1}{|j-\alpha|^\ell},\frac{1}{|j-\beta|^\ell}\right\},\quad \sup_{\substack{u\in I}}\left\{\frac{1}{Nn}\left|J_{u,\alpha}\right|=\frac{1}{Nn}\left|J_{u,\beta}\right|\right\}\]
    are bounded by an absolute constant (that does not depend on $N$ and $n$), there exists a constant $C>0$ such that
    \[|\det K_n|\le(Nn)!(CNn)^{Nn}\le(CN^2n^2)^{Nn}=\exp(2Nn\log(\sqrt{C}Nn)).\]
    Therefore, 
    \begin{align*}
        \log|\det A_n|&=\sum_{a\in I}\log L_a+\sum_{b\in I}\log L_b+\log|\det K_n|\\
        &\le2\sum_{\substack{u\in I\\2\le p<MNn}}w_u(p)\log p+o((Nn)^2)\\
    \end{align*}
    
    Since $L=\operatorname{lcm}\{1,2,\cdots,(\sqrt{MNn})^2\}$ and $w_u(p)=v_p(2L)$ for $2\le  p\le\sqrt{MNn}$, we have
    \begin{align*}
        \sum_{\substack{u\in I\\2\le p\le \sqrt{MNn}}}w_u(p)\log p&=Nn\left(\sum_{2\le p\le\sqrt{MNn}}v_p(L)\log p+\log2\right)\\
        &=Nn(\vartheta(\sqrt{MNn})+\psi(MNn)-\vartheta(MNn)+\log2)\\
        &=Nn(\sqrt{MNn}+MNn-MNn+o(Nn))\quad(\text{by prime number theorem})\\
        &=o((Nn)^2),
    \end{align*}
    where $\vartheta,\psi$ are the first and second Chebyshev functions.

    We calculate the contribution from primes $\sqrt{MNn}<p\le MNn$. Since we are interested in the limit $\limsup_{n\rightarrow\infty}\log|\det A_n|$, we can assume $p>\sqrt{MNn}\ge5$. By Lemma~\ref{p-adic_unit_lem},
    \[w'_u(p)=0\quad\text{if}\quad u<\begin{cases}
        \frac{2}{3}p & \text{if }u:\text{odd and }p\equiv\pm1\mod{5},\\
        \frac{2}{5}p & \text{if }u:\text{odd and }p\equiv\pm2\mod{5},\\
        \frac{1}{5}p & \text{if }u:\text{even and }p\equiv\pm1\mod{5},\\
        \frac{1}{3}p & \text{if }u:\text{even and }p\equiv\pm2\mod{5}.
    \end{cases}\]
    Thus, $w_u(p)=0$ if $u<X(i,p)$, where $i\in\{1,2\}$ such that $i\equiv u\mod{2}$ and
    \[X(i,p)=\begin{cases}
        \min\{2\theta Nn,\frac{2}{3}p,p-2(1-\theta)Nn,2p-2\theta Nn\} & \text{if }i=1\text{ and }p\equiv\pm1\mod{5},\\
        \min\{2\theta Nn,\frac{2}{5}p,p-2(1-\theta)Nn,2p-2\theta Nn\} & \text{if }i=1\text{ and }p\equiv\pm2\mod{5},\\
        \min\{2(1-\theta)Nn,\frac{1}{5}p,p-2\theta Nn\} & \text{if }i=2\text{ and }p\equiv\pm1\mod{5},\\
        \min\{2(1-\theta)Nn,\frac{1}{3}p,p-2\theta Nn\} & \text{if }i=2\text{ and }p\equiv\pm2\mod{5}.
    \end{cases}\]
    Therefore,
    \[|\{u\in I\mid w_u(p)=1\}|\le Nn-\frac{1}{2}\max\{0,X(1,p)\}-\frac{1}{2}\max\{0,X(2,p)\}+2.\]

    Define functions $g_1,g_2:[0,M]\rightarrow\mathbb{R}$ by
    \begin{align*}
        g_1(x)&=1-\frac{1}{2}\max\left\{0,\min\left\{2\theta,\frac{2}{3}x,x-2(1-\theta),2x-2\theta\right\}\right\}-\frac{1}{2}\max\left\{0,\min\left\{2(1-\theta),\frac{1}{5}x,x-2\theta\right\}\right\},\\
        g_2(x)&=1-\frac{1}{2}\max\left\{0,\min\left\{2\theta,\frac{2}{5}x,x-2(1-\theta),2x-2\theta\right\}\right\}-\frac{1}{2}\max\left\{0,\min\left\{2(1-\theta),\frac{1}{3}x,x-2\theta\right\}\right\}.
    \end{align*}
    Then, by the prime number theorem for arithmetic progressions, we have
    \begin{align*}
        &\limsup_{n\rightarrow\infty}\frac{1}{(Nn)^2}\sum_{\substack{\sqrt{MNn}<p\le MNn\\p\equiv\pm1\mod{5}}}\sum_{u\in I}w_u(p)\log p+\sum_{\substack{\sqrt{MNn}<p\le MNn\\p\equiv\pm2\mod{5}}}\sum_{u\in I}w_u(p)\log p\\
        \le&\limsup_{n\rightarrow\infty}\frac{1}{Nn}\left(\sum_{\substack{\sqrt{MNn}<p\le MNn\\p\equiv\pm1\mod{5}}}g_1\left(\frac{p}{Nn}\right)\log p+\sum_{\substack{\sqrt{MNn}<p\le MNn\\p\equiv\pm2\mod{5}}}g_2\left(\frac{p}{Nn}\right)\log p+\sum_{p\le MNn}\frac{2\log p}{Nn}\right)\\
        =&\frac{1}{2}\int_0^{M}g_1(x)dx+\frac{1}{2}\int_0^{M}g_2(x)dx+0=\frac{1}{2}\int_0^Mg(x)dx.
    \end{align*}
    Finally, we obtain
    \[\limsup_{n\rightarrow\infty}\frac{1}{(Nn)^2}\log|\det A_n|\le\int_0^{M}g(x)dx.\]
\end{proof}

\begin{proof}[Proof of Theorem~\ref{precisely_thm}]
    Let $n$ be a positive integer. 
    
    Let $p\ge 7$ be a Wall-Sun-Sun prime such that $0\le 2|I_p|-|T_p|-Nn$.
    Then, by Lemma~\ref{Matrix_rewrite_lem}, for all $a,b\in I_p$, we have
    \[(K_n)_{(a,b)}\equiv\begin{cases}
        \sum_{m\in T_p}E_{a,1}(m)O_{b,1}(m) & (\text{if }p\equiv\pm1\mod{5}), \\
        -\sum_{m\in T_p}E_{a,1}(m)O_{b,1}(m) & (\text{if }p\equiv\pm2\mod{5}),
    \end{cases}\mod{p}.\]
    Let $K_{n,p}, A_{n,p}$ be the submatrices obtained by restricting the indices of the matrices $K_n, A_n$ to $I_p$, respectively. Then, 
    \[K_{n,p}\equiv\begin{cases}
        \sum_{m\in T_p}X_m & (\text{if }p\equiv\pm1\mod{5}), \\
        -\sum_{m\in T_p}X_m & (\text{if }p\equiv\pm2\mod{5}),
    \end{cases}\mod{p},\]
    where 
    \[X_m=[E_{a,1}(m)O_{b,1}(m)]_{a,b\in I_p}.\]
    Because $\operatorname{rank}X_m\le1$, $\operatorname{rank}\overline{A_{n,p}}\le\operatorname{rank}\overline{K_{n,p}}\le|T_p|$, where $\overline{K_{n,p}}, \overline{A_{n,p}}$ are the reductions of matrices $K_{n,p}, A_{n,p}$ over the field $F_p$. Let $\overline{A_n}$ be the reduction of the matrix $A_n$ over the field $F_p$. By subadditivity of matrix rank, $\operatorname{rank}\overline{A_n}\le|T_p|+2(Nn-|I_p|)$.
    Therefore, 
    \[v_p(\det A_n)\ge Nn-\operatorname{rank}\overline{A_n}\ge2|I_p|-|T_p|-Nn.\]
    
    Let $R$ be an arbitrary fixed positive real number. Since $\det A_n\ne0$ and $\det A_n$ is an integer,
    \begin{align*}
        \log|\det A_n|&\ge\sum_{\substack{p\ge7:\text{Wall-Sun-Sun prime}\\2|I_p|-|T_p|-Nn\ge0}}(2|I_p|-|T_p|-Nn)\log p\\
        &\ge\sum_{\substack{p:\text{Wall-Sun-Sun prime}\\p\le RNn}}\max\{0,2|I_p|-|T_p|-Nn\}\log p,
    \end{align*}
    where we used the fact that $p=2,3,5$ are not Wall-Sun-Sun primes. Now, we have
    \begin{align*}
        &|I_p|\ge\begin{cases}
            \min\left\{\frac{1}{3}p,\theta Nn\right\}+\min\left\{\frac{1}{10}p,(1-\theta)Nn\right\}-2 & \text{if }p\equiv\pm1\mod{5},\\
            \min\left\{\frac{1}{5}p,\theta Nn\right\}+\min\left\{\frac{1}{6}p,(1-\theta)Nn\right\}-2 & \text{if }p\equiv\pm2\mod{5},
        \end{cases}\\
        &|T_p|\le\begin{cases}
            \frac{\beta-\alpha}{2}p+1=\frac{1}{15}p+1 & \text{if }p\equiv\pm1\mod{5},\\
            \frac{\gamma-\beta}{2}p+1=\frac{2}{15}p+1 & \text{if }p\equiv\pm2\mod{5}.
        \end{cases}
    \end{align*}
    Recall that functions $h_1,h_2:[0,R]\rightarrow\mathbb{R}$ were defined by
    \begin{align*}
        h_1(x)=\max\left\{0,2\min\left\{\frac{1}{3}x,\theta\right\}+2\min\left\{\frac{1}{10}x,1-\theta\right\}-\frac{1}{15}x-1\right\},\\
        h_2(x)=\max\left\{0,2\min\left\{\frac{1}{5}x,\theta\right\}+2\min\left\{\frac{1}{6}x,1-\theta\right\}-\frac{2}{15}x-1\right\}.
    \end{align*}
    Therefore, combining with the upper bound of Lemma~\ref{upper_bound_lem}, we have
    \begin{align}
        &\int_0^Mg(x)dx\ge\limsup_{n\rightarrow\infty}\frac{1}{(Nn)^2}\log|\det A_{n}|\\
        \ge&\limsup_{n\rightarrow\infty}\left(\frac{1}{Nn}\sum_{\substack{p\in W_1\\p\le RNn}}\left(h_1\left(\frac{p}{Nn}\right)-\frac{5}{Nn}\right)\log p+\frac{1}{Nn}\sum_{\substack{p\in W_2\\p\le RNn}}\left(h_2\left(\frac{p}{Nn}\right)-\frac{5}{Nn}\right)\log p\right)\\
        =&\limsup_{n\rightarrow\infty}\left(\frac{1}{Nn}\sum_{\substack{p\in W_1\\p\le RNn}}h_1\left(\frac{p}{Nn}\right)\log p+\frac{1}{Nn}\sum_{\substack{p\in W_2\\p\le RNn}}h_2\left(\frac{p}{Nn}\right)\log p\right)\label{int_f(x)>limsup_sum_g_i_equ}
    \end{align}
    where $W_i$ ($i=1,2$) is the set of Wall-Sun-Sun primes that are congruent to $\pm i$ modulo $5$, and we used the fact
    \[\sum_{\substack{p\in W_1\cup W_2\\p\le RNn}}5\log p=o((Nn)^2).\]

    Let
    \[\lambda=\liminf_{x\rightarrow\infty}\frac{|W^c\cap[0,x]|}{\pi(x)},\quad \vartheta_{W^c}(x)=\sum_{p\in W^c,~p\le x}\log p.\]
    Then, by Abel's summation formula,
    \[\frac{1}{x}\cdot\vartheta_{W^c}(x)=\frac{1}{x}\left(|W^c\cap[0,x]|\log x-\int_2^x\frac{|W^c\cap[0,t]|}{t}dt\right).\]
    By the prime number theorem and the definition of $\lambda$, we have
    \[\liminf_{x\rightarrow\infty}\frac{|W^c\cap[0,x]|\log x}{x}=\lambda.\]
    By the prime number theorem again, there exists a constant $C$ such that 
    \begin{align*}
        \frac{1}{x}\int_2^x\frac{|W^c\cap[0,t]|}{t}dt\le\frac{1}{x}\int_2^x\frac{\pi(t)}{t}dt\le\frac{1}{x}\int_2^x\frac{C}{\log t}dt\le\frac{C}{x}\left(\frac{\sqrt{x}}{\log2}+\frac{x}{\log\sqrt{x}}\right)
    \end{align*}
    for all $x\ge2$. Thus, this integral vanishes when we take $\limsup$ as $x\rightarrow\infty$. Therefore,
    \[\liminf_{x\rightarrow\infty}\frac{\vartheta_{W^c}(x)}{x}=\lambda.\]
    
    Take a sequence of positive real numbers $\{x_k\}_{k=1}^{\infty}$ such that
    \[\lim_{k\rightarrow\infty}x_k=\infty,\quad\lim_{k\rightarrow\infty}\frac{\vartheta_{W^c}(x_k)}{x_k}=\lambda.\]
    For each $k\ge1$, let $y_k\in[0,RN)$ be the unique real number such that $n_k\coloneqq(x_k+y_k)/RN$ is a positive integer. Then, since
    \[\frac{x_k}{x_k+y_k}\frac{\vartheta_{W^c}(x_k)}{x_k}\le\frac{\vartheta_{W^c}(x_k+y_k)}{x_k+y_k}\le\frac{x_k}{x_k+y_k}\frac{\vartheta_{W^c}(x_k)}{x_k}+\frac{(y_k+1)\log(x_k+y_k)}{x_k+y_k},\]
    we have 
    \begin{equation}
    \label{lim_vartheta/Nn_k_equ}
        \lim_{k\rightarrow\infty}\frac{\vartheta_{W^c}(RNn_k)}{Nn_k}=R\lambda.
    \end{equation}

    Let $f:[0,R]\rightarrow\mathbb{R}$ be a continuous, piecewise $C^1$, and monotonically nondecreasing function. Then, for each $i\in\{1,2\}$, $k\ge1$, and prime $p\le RNn_k$,
    \[f\left(\frac{p}{Nn_k}\right)\mathds{1}_{W^c}(p)+h_i\left(\frac{p}{Nn_k}\right)\mathds{1}_{W}(p)\ge\min\left\{f\left(\frac{p}{Nn_k}\right),h_i\left(\frac{p}{Nn_k}\right)\right\},\]
    where $W$ is the set of Wall-Sun-Sun primes and $\mathds{1}_{W},\mathds{1}_{W^c}$ are the characteristic functions of $W,W^c$, respectively. Thus, we have
    \begin{align*}
        &\frac{1}{Nn_k}\sum_{\substack{p\in W^c\\p\le RNn_k}}f\left(\frac{p}{Nn_k}\right)\log p+\frac{1}{Nn_k}\sum_{i=1}^2\sum_{\substack{p\in W_i\\p\le RNn_k}}h_i\left(\frac{p}{Nn_k}\right)\log p\\
        &\quad\ge\frac{1}{Nn_k}\sum_{i=1}^2\sum_{\substack{p\equiv\pm i\\p\le RNn_k}}\min\left\{f\left(\frac{p}{Nn_k}\right),h_i\left(\frac{p}{Nn_k}\right)\right\}\log p+\frac{1}{Nn_k}f\left(\frac{5}{Nn_k}\right)\log{5}.
    \end{align*}
    for all $k\ge1$. Since $f$ is continuous on $[0,R]$, $f$ is bounded. Thus, the second term of the left-hand side of the above inequality goes $0$ when $k\rightarrow\infty$. Consider the $\limsup$ as $k\rightarrow\infty$ of the rest three sums.

    By \eqref{int_f(x)>limsup_sum_g_i_equ}, the $\limsup$ of the second sum is less than or equal to the integral $\int_0^Mg(x)dx$.

    By the prime number theorem for arithmetic progressions, the limit of the third sum exists and equal to
    \[\frac{1}{2}\sum_{i=1}^2\int_0^R\min\{f(x),h_i(x)\}dx.\]

    For the first sum, by Abel's summation formula,
    \[\frac{1}{Nn_k}\sum_{\substack{p\in W^c\\p\le RNn_k}}f\left(\frac{p}{Nn_k}\right)\log p=\frac{\vartheta_{W^c}(RNn_k)f(R)}{Nn_k}-\frac{1}{(Nn_k)^2}\int_0^{RNn_k}\vartheta_{W^c}(x)f'\left(\frac{x}{Nn_k}\right)dx.\]
    Let $\varepsilon>0$ be an arbitrary positive real number. Take $r_0>0$ such that $\vartheta_{W^c}(x)\ge(\lambda-\varepsilon)x$ for all $x\ge r_0$.
    Now, we have
    \[\frac{1}{(Nn_k)^2}\int_0^{RNn_k}\vartheta_{W^c}(x)f'\left(\frac{x}{Nn_k}\right)dx=\int_0^{R}\frac{\vartheta_{W^c}(xNn_k)}{Nn_k}f'(x)dx\ge\int_{r_0/Nn_k}^{R}(\lambda -\varepsilon)xf'(x)dx,\]
    where we used the assumption that $f$ is monotonically nondecreasing.
    Therefore, since $\varepsilon$ was arbitrary, we obtain
    \[\liminf_{k\rightarrow\infty}\frac{1}{(Nn_k)^2}\int_0^{RNn_k}\vartheta_{W^c}(x)f'\left(\frac{x}{Nn_k}\right)dx\ge\lambda\int_0^Rxf'(x)dx.\]
    Finally, combining with \eqref{lim_vartheta/Nn_k_equ}, we have
    \[\limsup_{k\rightarrow\infty}\frac{1}{Nn_k}\sum_{\substack{p\in W^c\\p\le RNn_k}}f\left(\frac{p}{Nn_k}\right)\log p\le \lambda\left(Rf(R)-\int_0^Rxf'(x)dx\right)=\lambda\int_0^Rf(x)dx.\]

    Consequently, we obtain
    \[\lambda\int_0^Rf(x)dx+\int_0^Mg(x)dx\ge\frac{1}{2}\sum_{i=1}^{2}\int_0^R\min\{f(x),h_i(x)\}dx.\]
\end{proof}

\begin{proof}[Proof of Theorem~\ref{main_thm}]
    Let $\theta=\frac{27}{40},R=\frac{281}{20}$, and 
    \[f(x)=\min\left\{\frac{37}{50},\max_{0\le t\le x}h_1(t)\right\}.\]
    (See Remark~\ref{intro_to_initial_values_rmk} for the reason of this choice.) Then, $\int_0^Rf(x)dx>0$ and by Theorem~\ref{precisely_thm}, we have
    \[\lambda\ge\left(\displaystyle\frac{1}{2}\sum_{i=1}^2\int_0^R\min\{f(x),h_i(x)\}dx-\int_0^Mg(x)dx\right)\left/\displaystyle\int_0^Rf(x)dx\right.,\]
    where $M,g,h_1,h_2$ are as defined in the statement of Theorem~\ref{precisely_thm}.

    Then, we have $M=\frac{27}{8}$,
    \begin{align*}
        &\int_0^Rf(x)dx=\frac{36339}{4000},\quad\int_0^Mg(x)dx=\frac{63191}{19200},\quad\int_0^R\min\{f(x),h_1(x)\}dx=\frac{2119}{375},\\
        &\int_0^R\min\{f(x),h_2(x)\}dx=\frac{8023}{4800},\quad\text{and}\quad\lambda\ge\frac{35507}{872136}\approx0.04071269>0.0407.
    \end{align*}
\end{proof}

\begin{remark}
\label{intro_to_initial_values_rmk}
    First, we should consider $f$ such that $\int_0^Rf(x)dx>0$. To maximize
    \[F(\theta,R,f)=\left(\displaystyle\frac{1}{2}\sum_{i=1}^2\int_0^R\min\{f(x),h_i(x)\}dx-\int_0^Mg(x)dx\right)\left/\displaystyle\int_0^Rf(x)dx\right.,\]
    we should make 
    \[\int_0^R\min\{f(x),h_i(x)\}dx\quad(i=1,2)\]
    as large as possible, but make
    \[\int_0^Rf(x)dx\]
    as small as possible. We have the following facts:
    \begin{enumerate}
        \item $h_1(x)=0$ if $x\notin[\frac{5}{4},15]$,
        \item $h_2(x)=0$ if $x\notin[\frac{5}{3},\frac{15}{2}]$,
        \item $h_1(x)\ge h_2(x)$ for all $x\in[0,15]$ if $\theta\ge\frac{3}{5}$.
    \end{enumerate}

    So we set
    \[f(x)=\max_{0\le t\le x}h_1(t)\]
    for a moment, and conduct numerical experiments for $(\theta,R)\in[\frac{3}{5},1)\times[10,15]$. Then, the calculations indicate that $F(\theta,R,f)$ takes maximum around $\theta=\frac{27}{40}>\frac{3}{5}$ and $R=\frac{281}{20}$. From now on, we fix $\theta=\frac{27}{40}$ and $R=\frac{281}{20}$.

    Then, $h_1(x)$ takes its maximum $h_1(\frac{13}{4})=\frac{47}{60}$ and decreases on the interval $[\frac{13}{4},15]$. If we change the definition of $f$ to
    \[f(x)=\min\left\{c,\max_{0\le t\le x}h_1(t)\right\},\]
    we lose the contribution from $x$ such that $h_1(x)\ge c$ in the numerator of $F$, but we reduce the denominator of $F$ by about $(\frac{47}{60}-c)(R-\frac{13}{4})$. Again, numerical experiments suggest $c=\frac{37}{50}<\frac{47}{60}$.
\end{remark}

\section*{Acknowledgements}
I would like to thank my advisor, Nobuo Tsuzuki, for helpful discussions and for providing valuable comments on the manuscript. I would also like to thank Ryo Ichikawa for helpful suggestions concerning the notation and the presentation of the manuscript.

\section*{Declaration of AI Use}
AI tools were used at specific stages of the research and manuscript preparation, as described below. The tools used were ChatGPT-6 Luna, Gemini Neon, and Claude Sonnet 5.5. The manuscript was written by the author, who verified all mathematical arguments and calculations in the final manuscript independently of the AI tools. The author takes full responsibility for the correctness of the final manuscript.

ChatGPT-6 Luna was used to assist with the literature survey. The author consulted the original papers directly to confirm the statements of all cited results. For all results relied upon in the proofs presented in the main text, the author also read their proofs in the original sources. In addition, the author consulted \cite{Sun_Sun} to check those proofs.

Gemini Neon and Claude Sonnet 5.5 were used to assist in developing proofs and calculations. Ideas for varying the proportion of odd numbers in the index set $I$ and the optimization of $L_u$ were proposed by Gemini Neon and Claude Sonnet 5.5, respectively, and subsequently worked out in detail by the author. The treatment of primes $p\equiv\pm2\mod{5}$ was developed by the author.

The quantitative bound was added in Version 2; Version 1 established the infinitude of non-Wall-Sun-Sun primes. The idea of obtaining a quantitative bound first arose from discussions with the author's advisor. While Lemma~\ref{detK_n_nonzero_lem}, which is necessary for establishing the quantitative bound, was suggested by numerical computations conducted by the author, it was difficult to prove. Claude Sonnet 5.5 helped identify the underlying matrix structure (positive definiteness and negative definiteness of submatrices), and Gemini Neon helped refine the technical details. The author subsequently developed a simplified proof of Lemma~\ref{detK_n_nonzero_lem}, which is presented in the manuscript, and verified it independently.

Gemini Neon was also used to write the code for numerical experiments to determine an appropriate choice of $(\theta,R,f)$. The author recomputed all values, including intermediate calculations, by hand.

Finally, Gemini Neon and Claude Sonnet 5.5 were used to review the final manuscript, in particular to check for typographical and computational errors. The author evaluated each suggestion before making any changes.


\begin{thebibliography}{9}
\bibitem{Bachmann}
H. Bachmann, \textit{There are infinitely many non-Wolstenholme and non-Wieferich primes}, preprint, 	arXiv:2612.09531 [math.NT], 2026.

\bibitem{Matsusaka}
T. Matsusaka, \textit{One of the numbers $Z_\mathcal{A}(3)$ and $Z_\mathcal{A}(5)$ is non-zero}, preprint, 
arXiv:2611.36287 [math.NT], 2026.

\bibitem{McIntosh_and_Roettger}
R. J. McIntosh and E. L. Roettger, \textit{A search for Fibonacci-Wieferich and Wolstenholme primes}, Math. Comp. \textbf{76} (2007), no. 260, 2087--2094.

\bibitem{Peng}
W. Peng, \textit{ABC implies there are infinitely many
non-Fibonacci-Wieferich primes}, J. Number Theory \textbf{212} (2020), 354--375.

\bibitem{Sun_Sun}
Z.-H. Sun and Z.-W. Sun,
\textit{Fibonacci numbers and Fermat's last theorem},
Acta Arith. \textbf{60} (1992), no. 4, 371--388.

\bibitem{Sun1}
Z.-H. Sun, \textit{Combinatorial sum $\displaystyle\sum_{\substack{k=0\\k\equiv r\pmod{m}}}^{n}\binom{n}{k}$ and its applications in number theory III}, J. Nanjing Univ. Math. Biquarterly \textbf{12} (1995), 90-102.

\bibitem{Sun2}
Z.-H. Sun, \textit{Congruences for Fibonacci numbers}, Lecture notes, last revised February 24, 2009. 

\url{https://maths.hytc.edu.cn/__local/9/90/B7/31D51F15BE3E29B0B310C483AF0_50BA51F8_33744.pdf}

\bibitem{Williams}
H. C. Williams, \textit{A note on the Fibonacci quotient $F_{p-\varepsilon}/p$}, Canad. Math. Bull. \textbf{25} (1982), 366-370.

\end{thebibliography}
\end{document}